\documentclass[11pt,reqno]{amsart}

\usepackage{ebgaramond}
\usepackage{hyperref}
\hypersetup{hypertex=true, colorlinks=true, linkcolor=black, anchorcolor=black, citecolor=black}

\usepackage[capitalize, noabbrev, nameinlink]{cleveref} 

\usepackage{amsthm}
\usepackage{amsmath}
\usepackage{amssymb}
\usepackage{mathpazo}
\usepackage{mathrsfs}
\usepackage{mathtools}
\usepackage{libertine}

\usepackage{enumerate}
\usepackage[table, svgnames]{xcolor} 

\usepackage{verbatim}
\usepackage[all]{xy} 
\usepackage{tikz} 
\usepackage{tikz-cd}
\usetikzlibrary{shapes,arrows}

\newtheorem{theorem}{Theorem}[section]
\newtheorem{lemma}[theorem]{Lemma}
\newtheorem{corollary}[theorem]{Corollary}
\newtheorem{proposition}[theorem]{Proposition}

\theoremstyle{definition}

\newcommand\bp{{\bar\partial}}

\renewcommand{\bar}{\overline}

\newcommand{\beq}{\begin{equation}}
\newcommand{\eeq}{\end{equation}}
\newcommand{\ee}{\end{eqnarray*}}
\newcommand{\be}{\begin{eqnarray*}}

\newcommand{\bd}{\begin{enumerate}}
	\newcommand{\ed}{\end{enumerate}}

\renewcommand{\bp}{\bar{\partial}}

\newcommand{\RR}{{\mathbb R}}

\newcommand\cB{{\mathcal B}}

\newcommand\cH{{\mathcal H}}

\newcommand{\Ent}{\mathrm{Ent}}

\newcommand{\tr}{\mathrm{tr}}

\newcommand{\Ric}{\mathrm{Ric}}
\renewcommand{\d}{\mathrm{d}}

\newcommand{\Aut}{\mathrm{Aut}}

\newcommand{\ddc}{\mathrm{dd}^{\rm c}}

\DeclareFontFamily{U}{mathx}{}
\DeclareFontShape{U}{mathx}{m}{n}{<-> mathx10}{}
\DeclareSymbolFont{mathx}{U}{mathx}{m}{n}
\DeclareMathAccent{\widehat}{0}{mathx}{"70}
\DeclareMathAccent{\widecheck}{0}{mathx}{"71}

\allowdisplaybreaks[4]

\makeatletter
\newcommand{\constant}[2]{%
  \@ifundefined{c@#1counter}{\newcounter{#1counter}}{}%
  \refstepcounter{#1counter}%
  \protected@write\@auxout{}{%
    \string\newlabel{#2}{{\arabic{#1counter}}{\thepage}{}{#1@\arabic{#1counter}}{}}%
  }%
  #1_{\arabic{#1counter}}%
}
\makeatother

\usepackage[toc,page]{appendix}

\makeatletter
\renewcommand{\tocsection}[3]{%
  \indentlabel{\@ifnotempty{#2}{\bfseries\ignorespaces#1 #2\quad}}\bfseries#3}
\renewcommand{\tocsubsection}[3]{%
  \indentlabel{\@ifnotempty{#2}{\ignorespaces#1 #2\quad}}#3}

\newcommand\@dotsep{4.5}
\def\@tocline#1#2#3#4#5#6#7{\relax
  \ifnum #1>\c@tocdepth 
  \else
    \par \addpenalty\@secpenalty\addvspace{#2}%
    \begingroup \hyphenpenalty\@M
    \@ifempty{#4}{%
      \@tempdima\csname r@tocindent\number#1\endcsname\relax
    }{%
      \@tempdima#4\relax
    }%
    \parindent\z@ \leftskip#3\relax \advance\leftskip\@tempdima\relax
    \rightskip\@pnumwidth plus1em \parfillskip-\@pnumwidth
    #5\leavevmode\hskip-\@tempdima{#6}\nobreak
    \leaders\hbox{$\m@th\mkern \@dotsep mu\hbox{.}\mkern \@dotsep mu$}\hfill
    \nobreak
    \hbox to\@pnumwidth{\@tocpagenum{\ifnum#1=1\bfseries\fi#7}}\par 
    \nobreak
    \endgroup
  \fi}
\def\l@subsection{\@tocline{2}{0pt}{2.5pc}{5pc}{}}
\def\l@subsubsection{\@tocline{3}{0pt}{5pc}{5pc}{}}
\makeatother

\usepackage{fancyhdr}
\begin{document}

\title{Alternative proof of Chen--Cheng's existence of cscK metrics}

\subjclass[2020]{Primary 53C55; Secondary 53C21, 35J30, 35J60, 32W20}
\keywords{CscK metric; $G$-coercivity of Mabuchi functional, relative entropy}

\author{Yaxiong Liu}
\address{Mathematical Science Research Center, Chongqing University of Technology, No. 69, Hongguang Avenue, Banan District, Chongqing 400054, People's Republic of China}
\email{yxliu269@cqut.edu.cn}
\date{}

\begin{abstract} 
Motivated by \cite[Section~4.2]{LiuY26}, we provide an alternative proof of Chen--Cheng's existence for cscK metrics via Schauder's fixed point theorem.
We develop a unified approach to the $C^0$ and $C^2$
estimates based on relative entropy.
In particular, we establish a $C^0$-estimate with linear dependence on the entropy and the $C^2$-estimate without relying on $W^{2,p}$-estimates.

\end{abstract}
\maketitle

\tableofcontents

\section{Introduction}

Finding a canonical metric on K\"ahler manifolds is the classical, central problem in K\"ahler geometry, arising from Yau's breakthrough for Calabi conjecture \cite{Yau78a}.
In particular, the interest one is the constant scalar curvature K\"ahler (cscK) metric.
Tian's properness conjecture \cite{TG00, Tian94}  predicts that the existence of cscK metric is equivalent the properness of Mabuchi functional.
The conjecture has been solved by \cite{DR17} for K\"ahler--Einstein metrics, \cite{CC21b}, \cite{BDL20} for cscK metrics (see also \cite{AJL23}, \cite{HLiu23}, \cite{DNJL26} for the general weighted cscK metrics).

Let $(X,\omega)$ be a compact connected klt K\"ahler manifold of complex dimension $n\geq2$. Let $G=\Aut_0(X)$ be the identity component of automorphism group of $X$.
We use the convention $\ddc=\frac{\sqrt{-1}}{2\pi}\partial\bp$ and write
\begin{align*}
	\cH_\omega\coloneqq
	\{u\in C^\infty:\omega_u\coloneqq\omega+\ddc u>0 \},
	\quad \cH_0\coloneqq\{u\in\cH_\omega:\sup_Xu=0 \}.
\end{align*}
For any $u\in\cH_\omega$, the Mabuchi functional $M$ in $[\omega]$ is defined by 
\begin{align*}
	M(u)\coloneqq H(u) -E_{\Ric(\omega)}(u)+\bar{s}E(u),
\end{align*}
where
\begin{align*}
	H(u)
	\coloneqq V_\omega^{-1}\int_X\log\left(\frac{\omega_u^n}{\omega^n}\right)\omega_u^n
\end{align*}
and
\begin{align*}
	 E(u) \coloneqq \frac{1}{(n+1)V_\omega}\sum_{j=0}^n \int_X u\,\omega_u^j\wedge\omega^{n-j}, \quad E_{\Ric(\omega)}(u)\coloneqq
	\frac{1}{V_\omega}\sum_{k=0}^{n-1}\int_Xu\Ric(\omega)\wedge\omega_u^k\wedge\omega^{n-1-k}.
\end{align*}

\begin{theorem}[Chen--Cheng]
\label{thm:CC-main}
	
	Suppose Mabuchi functional $M$ is $G$-coercive, that is, there exist $\lambda_c>0$ and $C_c>0$ such that for any $u\in\cH_0$,
	\begin{align*}
		M(u)\geq \lambda_c\inf_{\sigma\in G}\d_1(0,\sigma\cdot u)-C_c,
	\end{align*}
	then there exists a cscK metric in $[\omega]$.
\end{theorem}

In \cite{CC21a, CC21b}, the authors expressed the cscK equation $s(\omega_u)=\bar s$ to a couple of system
\begin{align}
\label{eq:cscK-equ}
	\begin{cases}
		(\omega+\ddc u)^n=e^F\omega^n, \quad \sup_Xu=0, \\
		\Delta_uF=\tr_u\Ric(\omega)-\bar s.
	\end{cases}
\end{align}
By constructing the auxiliary Monge--Amp\`ere and using the Alexandrov--Bakelman--Pucci maximum principle, they established the $C^0$-estimate of $u, F$. Then they derived the $W^{2,p}$-estimate. Finally, they proved the $C^2$-estimate of $u$ and gradient estimate of $F$ based on $W^{2,p}$-estimate and Moser iteration.
Once apriori estimates were established, using the classical continuity method, Chen--Cheng \cite{CC21b} proved the existence of cscK metrics.

\medskip

Motivated by \cite[Section~4.2]{LiuY26}, we provide a new argument for Chen--Cheng's Theorem~\ref{thm:CC-main} based on the Schauder fixed point theorem. 
Our main theorem is the following apriori estimates.

\begin{theorem}
\label{thm:main}
	Suppose $u\in\cH_0$ satisfies   
	\begin{align*}
		F_u\coloneqq\log\frac{\omega_u^n}{\omega^n}, \qquad
		|\Delta_{u}F_u|\leq K(1+\tr_{u}\omega),
	\end{align*}
	for some $K>0$. Then there exists a constant $C_0=C(K,\alpha_\omega)$ such that
	\begin{align}
	\label{eq:qua-ent}
		\|u\|_{L^\infty}+\|F_u\|_{L^\infty}\leq C_0(1+H(u)).
	\end{align}
	If $H(u)\leq H_0$, for any $\gamma\in(0,1)$, there exists $C=C(X,\omega,K,H_0,\gamma)>0$ such that
	\begin{align*}
		C^{-1}\omega\leq\omega_u\leq C\omega, \quad
		\|F\|_{C^\gamma(X,\omega)}+\|u\|_{C^{2,\gamma}(X,\omega)}\leq C.
	\end{align*} 
\end{theorem}

One of the main features of our approach is that both the
$C^0$ and $C^2$ estimates are obtained by a unified argument based on relative entropy. The underlying idea is to derive an $L^\infty$-estimate for a suitable positive function from its $L^1$-bound by controlling the relative entropies of the suitable probability measures associated. 
In particular, this approach allows us to establish  a quantitative $C^0$-estimate
with explicit linear dependence on the entropy, and
the $C^2$-estimate directly, without first deriving
$W^{2,p}$-estimates.

More precisely, for $Q\in C^\infty(X)_{>0}$ and $q\geq 1$, we consider its associated probability measure
\begin{align*}
	\nu_{Q,q}\coloneqq\frac{Q^q\omega_u^n}{\int_XQ^q\omega_u^n}.
\end{align*} 
Our starting point is the following elementary identity
\begin{equation}\label{eq:ent-identity}
 \log\frac{\|Q\|_{L^\infty}}{\|Q\|_{L^1(\omega_u^n)}}
 =\int_1^\infty
 \frac{\Ent_{\omega_u^n}(\nu_{Q,q})}{q^2}\,dq.
\end{equation}
Thus, the problem of estimating the $\sup_XQ$
reduces to controlling the growth of the relative entropy
as $q$ tends to infinity.

\bigskip

The rest of the paper is organized as follows.
In Section~\ref{sec:C0-estimate}, we develop the relative entropy argument and prove the quantitative $C^0$-estimate \eqref{eq:qua-ent}.
In Section~\ref{sec:C2-estimate}, again using the relative entropy argument, we prove the $C^2$-estimate.
In Section~\ref{sec:A fixed point proof}, we provide alternative proof of Chen--Cheng's Theorem~\ref{thm:CC-main} by employing Schauder fixed point theorem (\cite[Theorem~4,2]{LiuY26}) and estimates in \S\ref{sec:C0-estimate}, \ref{sec:C2-estimate}.

\medskip

\noindent \textbf{Acknowledgments.} 
The author was partially supported by NSFC grant 12601149, the Scientific Research Foundation of Chongqing University of Technology (No.2026ZDZ026).

\medskip
\noindent \textbf{Use of AI.} 
Motivated by the fixed point argument in the author's previous
work \cite[Section~4.2]{LiuY26}, the author sought an alternative
proof of the Chen--Cheng existence theorem for cscK metrics.

During discussions between the author and GPT-6.3 Astra, GPT-6.3 Astra suggested using relative entropy to derive the $C^0$-estimate.
The author subsequently proposed extending this approach to the $C^2$-estimate by directly estimating $\tr_u\omega$, without first establishing
$W^{2,p}$-estimates.
The key ideas underlying the proofs in Sections 2 and 3 were suggested by GPT-6.3 Astra. The author subsequently simplified the calculations proposed
by GPT-6.3 Astra, reducing them to the standard computations presented in these two sections, and developed these ideas into the proofs in their present form.

All mathematical arguments in the final version were written by the author, who take full responsibility for the content of this paper.

\section{$C^0$-estimate}
\label{sec:C0-estimate}
In this section, we develop a relative entropy argument to prove the $C^0$-estimate. 

\bigskip

For probability measure $\mu,\nu$ with smooth density, then
\begin{align*}
	\Ent_\mu(\nu)\coloneqq 
	\int_X\log\left(\frac{\d\nu}{\d\mu}\right)\d \nu.
\end{align*}
By \cite[Proposition	~2.10 (i)]{BBEGZ19}, for $g\in C^0(X)$, one has
\begin{align}
\label{eq:ent-ineq}
	\int_X g\d \nu\leq \Ent_\mu(\nu)+\log\int_X e^g\d \mu.
\end{align}

We may assume $V_\omega=1$.
For a positive function $f$ and $q\geq 1$, we recall
\begin{align}
	\nu_{f,q}\coloneqq\frac{f^q\omega_u^n}{\int_Xf^q\omega_u^n}.
\end{align}

\begin{lemma}
\label{lem:deri-Lq=ent}
	For $f\in C^\infty(X)_{>0}$ and $q\in\RR_{\geq1}$, then
	\begin{align}
	\label{eq:deri-Lq=ent}
		\frac{\d}{\d q}\log\|f\|_{L^q(\omega_u^n)}
		=\frac{\Ent_{\omega_u^n}(\nu_{f,q})}{q^2}.
	\end{align}
	Moreover, for a smooth probability measure $\mu$. we have
	\begin{align}
		\label{eq:ent-formula}
		\Ent_{\omega_u^n}(\mu)
		=\sup_{\phi\in\cH_0}\int_X\log\frac{\omega_\phi^n}{\omega_u^n}\d \mu.
	\end{align}
\end{lemma}
\begin{proof}
For simplicity, we denote
\begin{align*}
	I_{f}(q)\coloneqq\int_X f^q\omega_u^n.
\end{align*}
	By dominated convergence theorem, one has
	\begin{align*}
		\frac{\d}{\d q}I_{f}(q)
		=\lim_{\delta\rightarrow0}\int_X\frac{f^{q+\delta}-f^q}{\delta}\omega_u^n
		=\int_X f^q\log f\omega_u^n,
	\end{align*}
	which yields
	\begin{align*}
		\frac{I_f'(q)}{I_f(q)}
		=\int_X\log f\,\d\nu_{f,q}.
	\end{align*}
	Thus we have
	\begin{align*}
		q^2\frac{\d}{\d q}\log\|f\|_{L^q(\omega_u^n)}
		=-\log I_f(q)+q \frac{I_f'(q)}{I_f(q)}
		=&\int_X(q\log f-\log I_f(q))\d\nu_{f,q} \\
		=&\int_X\log\frac{\d \nu_{f,q}}{\omega_u^n}\d\nu_{f,q}
		=\Ent_{\omega_u^n}(\nu_{f,q}).
	\end{align*}
	For any $\phi\in\cH_0$, one has
	\begin{align*}
		\Ent_{\omega_u^n}(\mu)-\int_X\log\frac{\omega_\phi^n}{\omega_u^n}\d\mu
		=\int_X\log\left(\frac{\d\mu/\omega_u^n}{\omega_\phi^n/\omega_u^n} \right)\d\mu
		=\Ent_{\omega_\phi^n}(\mu)\geq0.
	\end{align*}
	For the reverse inequality, by Calabi--Yau theorem,  there exists $\psi\in\cH_0$ such that $\omega_\psi^n=\mu$. Then
	\begin{align*}
		\Ent_{\omega_u^n}(\mu)
		=\int_X\log\frac{\omega_\psi^n}{\omega_u^n}\d\mu
		\leq \sup_{\phi\in\cH_0}\int_X\log\frac{\omega_\phi^n}{\omega_u^n}\d \mu.
	\end{align*}
	Thus we prove \eqref{eq:ent-formula}.
\end{proof}
Integrating \eqref{eq:deri-Lq=ent} from $1$ to $R$ and letting $R\rightarrow\infty$ yields \eqref{eq:ent-identity}, since $\|f\|_{L^R(\omega_u^n)}\rightarrow\|f\|_{L^\infty}$.

Note that
\begin{align}
\label{eq:density-tr}
	\left( \frac{\omega_\phi^n}{\omega_u^n}\right)^{1/n}
	\leq \frac{1}{n}\tr_u\omega_\phi.
\end{align}
By \eqref{eq:ent-formula} and Jensen's inequality, we obtain
\begin{align}
\label{eq:ent-ineq-tr}
	\Ent_{\omega_u^n}(\mu)
		\leq n\log\left(\frac{1}{n}\sup_{\phi\in\cH_0}\int_X\tr_u\omega_\phi\d \mu\right).
\end{align}

\begin{proposition}
\label{prop:ent-bound-Linfty}
	Suppose that $Q\in C^\infty(X)$ satisfies
	\begin{align*}
		Q\geq \max\{F_u,1\}, \qquad 
		\Delta_uQ\geq \tr_u\omega-D,
	\end{align*}
	for some $D>0$.
	Then there exists a constant $C=C(n,D,\alpha_\omega)$ such that for any $q\geq1$,
	\begin{align*}
		\Ent_{\omega_u^n}(\nu_{Q,q})
		\leq n\log(Cq^2), \qquad
		\|Q\|_{L^\infty(\omega_u^n)}
		\leq C\int_X Q\omega_u^n.
	\end{align*}
\end{proposition}
\begin{proof}
	For $\phi\in\cH_0$, one denotes $g\coloneqq (-\alpha\phi-Q)_+$, where $0<\alpha<\alpha_\omega$ and $\alpha_\omega$ is the $\alpha$-invariant of $[\omega]$ (see \cite{Tian87}).
	According to the definition of $\alpha$-invariant, then
	\begin{align*}
		\int_X e^g\omega_u^n
		\leq 1+\int_Xe^{-\alpha\phi-Q+F}\omega^n
		\leq 1+C_\alpha.
	\end{align*}
	The elementary fact $x^q\leq (\frac{q}{e})^qe^x$ for $x\geq0$ yields
	\begin{align*}
		\alpha\|\phi\|_{L^q(\omega_u^n)}
		\leq \|Q\|_{L^q(\omega_u^n)}+\|g\|_{L^q(\omega_u^n)}
		\leq \|Q\|_{L^q(\omega_u^n)}+C_\alpha q
		\leq Cq\|Q\|_{L^q(\omega_u^n)}.
	\end{align*}
	One has
	\begin{align*}
		\int_XQ^q(\tr_u\omega-D)\omega_u^n
		\leq \int_XQ^q\Delta_uQ\omega_u^n
		=-q\int_XQ^{q-1}|\partial Q|_{\omega_u}^2\omega_u^n\leq0.
	\end{align*}
	Note that $\Delta_uQ^q\geq-qDQ^{q-1}$.
	By integration by parts and H\"older inequality, we have
	\begin{align*}
		\int_X\tr_u\omega_\phi\d\nu_{Q,q}
		=\int_X\tr_u\omega\d\nu_{Q,q}
		+\frac{1}{I_Q(q)}\int_X\phi\Delta_uQ^q\omega_u^n
		\leq& D+\frac{Dq}{I_Q(q)}\int_X(-\phi)Q^{q-1}\omega_u^{n} \\
		\leq& D+Dq\frac{\|\phi\|_{L^q(\omega_u^n)}}{\|Q\|_{L^q(\omega_u^n)}}
		\leq Cq^2.
	\end{align*}
	By \eqref{eq:ent-ineq-tr}, we obtain the first inequality.
	
	Integrating \eqref{eq:deri-Lq=ent} yields
	\begin{align*}
		\log\frac{\|Q\|_{L^\infty}}{\|Q\|_{L^1(\omega_u^n)}}
		=\int_1^\infty	\frac{\Ent_{\omega_u^n}(\nu_{Q,q})}{q^2} \d q
		\leq n\int_1^\infty\frac{\log(Cq^2)}{q^2}\d q
		=n(\log C+2).
	\end{align*}
	We finish the proof.
\end{proof}

\begin{corollary}
\label{cor:C0}
	Under the hypotheses of \textup{Theorem~\ref{thm:main}}. Then there exists a constant $C_0=C(K,\alpha_\omega)$ such that
	\begin{align}
		\|u\|_{L^\infty}+\|F_u\|_{L^\infty}\leq C_0(1+H(u)).
	\end{align}
\end{corollary}
\begin{proof}
	Set $B_0\coloneqq K+1$ and $Q=\sqrt{1+F^2}-B_0u$.
	Then $Q\geq 1$, $Q\geq |F|+B_0|u|$ and
	\begin{align*}
		\Delta_uQ\geq\frac{F}{\sqrt{1+F^2}}\Delta_uF-B_0(n-\tr_u\omega)
		\geq-K(1+\tr_u\omega)-B_0(n-\tr_u\omega)
		=\tr_u\omega-(nB_0+K).
	\end{align*}
	By \eqref{eq:ent-ineq} and choosing $0<\alpha<\alpha_\omega$, one has
	\begin{align*}
		\alpha\int_X(-u)\omega_u^n
		\leq H(u)+\log\int_Xe^{-\alpha u}\omega^n
		\leq H(u)+\log C_\alpha.
	\end{align*}
	Note that
	\begin{align*}
		\int_X|F|\omega_u^n\leq H(u)+\frac{2}{e}.
	\end{align*}
	Then we have
	\begin{align*}
		\int_XQ\omega_u^n
		\leq \int_X(2(1+|F|)+B_0|u|)\omega_u^n
		\leq (2+B_0\alpha^{-1})H(u)+2+\frac{4}{e}+B_0\alpha^{-1}\log C_\alpha.
	\end{align*}
	Applying Proposition~\ref{prop:ent-bound-Linfty}, we finish the proof.
\end{proof}

\section{$C^2$-estimate}
\label{sec:C2-estimate}

In this section, we will bound $\tr_u\omega$ from above by applying the entropy identity \eqref{eq:ent-identity} for a suitable test function.

\begin{proposition}
\label{prop:C2-estimate}
	Under the hypotheses of \textup{Theorem~\ref{thm:main}}. Then there exists a constant $C_1=C(K,\alpha_\omega, H_0)$ such that $\tr_u\omega\leq C_1$.
\end{proposition}
For simplicity, we denote $T\coloneqq\sup_X\tr_u\omega+1$. By Corollary~\ref{cor:C0}, one has $\tr_u\omega\geq ne^{-F/n}\geq c>0$

\begin{lemma}
	\label{lem:integ-Chern-Lu}
	For any $g\in C^\infty(X)_{>0}$, then there exists a constant $K_{CL}=C(\Ric(\omega),{\rm Bisec}(\omega))>0$ such that
	\begin{align*}
		\int_Xg\Delta_u\log\tr_u\omega\,\omega_u^n
		\geq-K_{CL}\int_Xg\tr_u\omega\,\omega_u^n-\frac{1}{4}\int_Xg|\partial F|_u^2\,\omega_u^n
		-\left(H_u(g)\int_Xg|\partial F|_u^2\,\omega_u^n \right)^{1/2},
	\end{align*}
	where we denote
	\begin{align*}
		H_u(g)\coloneqq \int_Xg|\partial\log g|_u^2\,\omega_u^n
	\end{align*}
\end{lemma}
\begin{proof}
	For any $z\in X$, one chooses the normal coordinate at $z$ such that
	\begin{align*}
		\omega_{i\bar j}=\delta_{i\bar j}, \quad
		\partial_k\omega_{i\bar j}=0, \quad
		\omega_{u,i\bar j}=\lambda_i\delta_{ij}, \quad
		\lambda_i=1+u_{i\bar i}.
	\end{align*}
	By the Chern--Lu formula (see \cite[Proposition~7.1]{Rub14}) to the identity map $\iota:(X,\omega_u)\rightarrow (X,\omega)$, one has
	\begin{align}
	\label{eq:CL-formula}
		\Delta_u\log \tr_u\omega
		=\frac{1}{\tr_u\omega}\sum_i\frac{\Ric(\omega_u)_{i\bar i}}{\lambda_i^2}
		 -\frac{1}{\tr_u\omega}\sum_{i,k}\frac{R_{i\bar i k\bar k}}{\lambda_i\lambda_k}
		 +\frac{1}{\tr_u\omega}|\nabla\partial\iota|^2-|\partial\log\tr_u\omega|_u^2,
	\end{align}
	where $\nabla$ is the connection induced by $\omega_u$, $\omega$, given by
	\begin{align*}
		(\nabla_k\partial\iota)_i^j
		=\Gamma(\omega)_{ki}^j-\Gamma(\omega_u)_{ki}^j
		=-\frac{u_{i\bar j k}}{\lambda_j}.
	\end{align*}
	Since $(\tr_u\omega)_k=-\sum_i\frac{u_{i\bar i k}}{\lambda_i^2}$, then one has
	\begin{align}
		\frac{1}{\tr_u\omega}|\nabla\partial\iota|^2-|\partial\log\tr_u\omega|_u^2
		=&\frac{1}{\tr_u\omega}\sum_{i,j,k}\frac{|u_{i\bar j k}|^2}{\lambda_i\lambda_k\lambda_j^2}
		 -\sum_k\frac{|(\log\tr_u\omega)_k|^2}{\lambda_k} \nonumber\\
		 =&\frac{1}{\tr_u\omega}\sum_{i,j,k}\frac{1}{\lambda_i\lambda_k}\left|\frac{u_{i\bar j k}}{\lambda_j}+\delta_{ij}(\log\tr_u\omega)_k \right|^2 \nonumber \\
		 \geq& \frac{1}{\tr_u\omega}\sum_i\frac{1}{\lambda_i}\sum_k\frac{1}{\lambda_k}\left|\frac{u_{i\bar k k}}{\lambda_k}+\delta_{ik}(\log\tr_u\omega)_k \right|^2 \nonumber \\
		 \geq&\frac{1}{(\tr_u\omega)^2}\sum_i\frac{1}{\lambda_i}\left|\sum_k\frac{u_{i\bar k k}}{\lambda_k^2}+\frac{(\log\tr_u\omega)_i}{\lambda_i} \right|^2 \nonumber \\
		 =&\frac{1}{(\tr_u\omega)^2}\sum_i\frac{1}{\lambda_i}\left|-(\tr_u\omega)_i+\frac{(\log\tr_u\omega)_i}{\lambda_i} \right|^2   \nonumber\\
		 =&\sum_i\frac{1}{\lambda_i}\left(1-\frac{1}{\tr_u\omega\lambda_i} \right)^2|(\log\tr_u\omega)_i|^2, 
		 \label{eq:remainder-CL}
	\end{align}
	where we have used the Cauchy--Schwarz inequality for the fourth line and K\"ahler symmetry for the fifth line. 
	Combining with \eqref{eq:CL-formula} yields
	\begin{align}
	\label{eq:Lap_u-tr_u-omega}
		\Delta_u\log \tr_u\omega
		\geq -C_\omega\tr_u\omega-\frac{1}{\tr_u\omega}\sum_i\frac{F_{i\bar i}}{\lambda_i^2}
		+\sum_i\frac{1}{\lambda_i}\left(1-\frac{1}{\tr_u\omega\lambda_i} \right)^2|(\log\tr_u\omega)_i|^2,
	\end{align}
	where $C_\omega>0$ is a constant such that $\Ric(\omega)\geq-C_\omega\omega$ and ${\rm Bisec}(\omega)\leq C_\omega$.
	By integration by parts and $\nabla_i^u(\omega_u^{i\bar j}\omega_u^{k\bar\ell}\omega_{k\bar j})
	=\omega_u^{i\bar j}\omega_u^{k\bar\ell}\nabla_k^u\omega_{i\bar j}=\omega_u^{k\bar\ell}(\tr_u\omega)_k$, one has
	\begin{align*}
		-\int_X\frac{g}{\tr_u\omega}\sum_i\frac{F_{i\bar i}}{\lambda_i^2}\omega_u^n
		=\int_X\sum_i\frac{g_iF_{\bar i}}{\tr_u\omega \lambda_i^2}\omega_u^n
		+\int_Xg\sum_i\frac{1}{\lambda_i}\left(1-\frac{1}{\tr_u\omega\lambda_i} \right)(\log\tr_u\omega)_iF_{\bar i}\,\omega_u^n.
	\end{align*}
	Since $\frac{1}{\tr_u\omega\lambda_i}\leq 1$, then by the Cauchy--Schwarz inequality, 
	\begin{align*}
		\left|\int_X\sum_i\frac{g_iF_{\bar i}}{\tr_u\omega \lambda_i^2}\omega_u^n \right|
		\leq \int_X\sum_i\frac{|g_i||F_i|}{\lambda_i}\omega_u^n
		\leq&\int_X\left(\sum_i\frac{|g_i|^2}{\lambda_i} \right)^{\frac{1}{2}}\left(\sum_i\frac{|F_i|^2}{\lambda_i} \right)^{\frac{1}{2}}\omega_u^n \\
		=&\int_X|\partial g|_u|\partial F|_u\omega_u^n
		\leq \left(\int_Xg^{-1}|\partial g|_u^2\omega_u^n\right)^{\frac{1}{2}}\left( \int_Xg|\partial F|_u^2\omega_u^n\right)^{\frac{1}{2}} \\
		&\qquad\qquad\qquad\quad\  
		=\sqrt{H_u(g)}\left( \int_Xg|\partial F|_u^2\omega_u^n\right)^{\frac{1}{2}}.
	\end{align*}
	On the other hand,
	\begin{align*}
		&\sum_i\frac{1}{\lambda_i}\left(1-\frac{1}{\tr_u\omega\lambda_i} \right)^2|(\log\tr_u\omega)_i|^2
		+\Re \sum_i\frac{1}{\lambda_i}\left(1-\frac{1}{\tr_u\omega\lambda_i} \right)(\log\tr_u\omega)_iF_{\bar i} \\
		=&\sum_i\frac{1}{\lambda_i}\left| (1-\frac{1}{\tr_u\omega\lambda_i})(\log\tr_u\omega)_i+\frac{F_i}{2}\right|^2-\frac{|\partial F|_u^2}{4}
		\geq -\frac{|\partial F|_u^2}{4}.
	\end{align*}
	Combining the above two estimates with \eqref{eq:Lap_u-tr_u-omega} proves the Lemma.
\end{proof}

\begin{lemma}
	\label{lem:ent-H_u()}
	For any $g\in C^\infty(X)_{>0}$ with $\int_Xg\omega_u^n=1$, then there exists a constant $K_1=C(\|u\|_{L^\infty},n,\alpha_\omega)>0$ such that
	\begin{align*}
		\Ent_{\omega_u^n}(g\omega_u^n)\leq 2n\log(1+H_u(g))+2n\log K_1.
	\end{align*}
\end{lemma}
\begin{proof}
	One chooses $\phi\in \cH_0$ such that $\omega_\phi^n=g\omega_u^n$.
	We consider the test function $Q_1\coloneqq 1+u-\inf_Xu-\phi$. Then $\Delta_uQ_1=n-\tr_u\omega_\phi$ and
	\begin{align*}
		\Delta_u\log Q_1=\frac{n-\tr_u\omega_\phi}{Q_1}-|\nabla^u\log Q_1|^2.
	\end{align*}
	By integration by parts and \eqref{eq:density-tr}, we have
	\begin{align*}
		n\int_Xg^{1+1/n}Q_1^{-1}\omega_u^n
		\leq \int_Xg\frac{\tr_u\omega_\phi}{Q_1}\omega_u^n
		=&~n\int_XgQ_1^{-1}\omega_u^n
		+\int_Xg\Big(\langle\partial\log g,\partial\log Q_1\rangle-|\partial\log Q_1|_u^2\Big)\omega_n^n \\
		\leq&~ n+\frac{1}{4}H_u(g).
	\end{align*}
	By Jensen's inequality for $g\omega_u^n$, we obtain
	\begin{align}
	\label{eq:from-Jensen}
		\frac{1}{n}\Ent_{\omega_u^n}(g\omega_u^n)
		-\int_Xg\log Q_1\omega_u^n
		\leq\log\int_Xg^{1+1/n}Q_1^{-1}\omega_u^n
		\leq\log\left(1+\frac{1}{4n}H_u(g)\right).
	\end{align}
	By \eqref{eq:ent-ineq}, one has
	\begin{align*}
		\int_X2n\log Q_1\cdot g\omega_u^n
		\leq \Ent_{\omega_u^n}(g\omega_u^n)+\log\int_X e^{2n\log Q_1}\omega_u^n
		\leq \Ent_{\omega_u^n}(g\omega_u^n)+C,
	\end{align*}
	where $C=C(\|u\|_{L^\infty},n,\alpha_\omega)>0$.
	Combining with \eqref{eq:from-Jensen}, we finish the proof.
\end{proof}

\begin{lemma}
\label{lem:integrability-|par F|_u^2}
There exists constants $\lambda=\lambda(\|F\|_{L^\infty})>0$ and $C_\lambda=C(c,K,\|F\|_{L^\infty},\Ric(\omega))>0$ such that
\begin{align*}
	\int_Xe^{\lambda T^{-1}|\partial F|_u^2}\omega_u^n
	\leq C_\lambda.
\end{align*}
\end{lemma}
\begin{proof}
	Let $\chi(s)\coloneqq\frac{s}{2}+\delta s^2$ for $0<\delta\leq\frac{1}{4}(1+\|F\|_{L^\infty}^2)^{-1}$. We consider the test function $v\coloneqq e^{\chi(F)}|\partial F|_u^2$.
	We first modify the calculation in \cite[(4.3)]{CC21a}.
	By the Bochner formula, one has
	\begin{align*}
		\Delta_u|\nabla^uF|^2
		=|\nabla^2F|_u^2+|\nabla^u\bar{\nabla}^uF|^2+\Ric(\omega_u)(\nabla^uF,\nabla^uF)+2\Re\langle\nabla^uF,\nabla^u\Delta_uF\rangle. 
	\end{align*}
	Then
	\begin{align*}
		e^{-\chi(F)}\Delta_u(v)
		=&|\nabla^u\nabla^uF+\chi'(F)\partial F\otimes\partial F|_u^2+|\nabla^u\bar{\nabla}^uF|^2+(2\chi'(F)-1)\nabla^u\bar{\nabla}^uF(\nabla^uF,\nabla^uF) \\
		&+\chi''(F)|\partial F|_u^4
		+\Ric(\omega)(\nabla^uF,\nabla^uF)+\chi'(F)\Delta_uF|\partial F|_u^2+2\Re\langle\nabla^uF,\nabla^u\Delta_uF\rangle.
	\end{align*}
	Since $\nabla^u\bar{\nabla}^uF(\nabla^uF,\nabla^uF)\leq|\nabla^u\bar{\nabla}^uF|_u|\nabla^uF|^2$, then one has
	\begin{align*}
		|\nabla^u\bar{\nabla}^uF|^2+(2\chi'(F)-1)\nabla^u\bar{\nabla}^uF(\nabla^uF,\nabla^uF)+\chi''(F)|\partial F|_u^4
		\geq&(\chi''-(\chi'-\frac{1}{2})^2)|\partial F|_u^4 \\
		=&(2\delta-4\delta^2F^2)|\partial F|_u^4
		\geq \delta|\partial F|_u^4.
	\end{align*}
	Since $|\Delta_uF|\leq K(1+c^{-1})\tr_u\omega$ and $\Ric(\omega)(\nabla^uF,\nabla^uF)\geq- C'\tr_u\omega|\nabla^uF|^2$, it follows that
	\begin{align}
	\label{eq:Lap_uv}
		\Delta_uv\geq c_0v^2-C_\omega v\tr_u\omega+2e^{\chi(F)}\Re\langle\nabla^uF,\nabla^u\Delta_uF\rangle, 
	\end{align}
	where $c_0=c(\|F\|_{L^\infty})>0$ and $C_\omega=C(\|F\|_{L^\infty},K,c, C')>0$.
	Multiplying \eqref{eq:Lap_uv} by $e^{v/T}$ and integrating yield
	\begin{align*}
		-\frac{1}{T}\int_Xe^{v/T}|\partial v|_u^2\omega_u^n
		\geq c_0\int_X e^{v/T}v^2\omega_u^n-C_\omega\int_Xe^{v/T}v\tr_u\omega\,\omega_u^n
		+2\int_Xe^{\chi(F)+v/T}\Re\langle\nabla^uF,\nabla^u\Delta_uF\rangle\omega_u^n.
	\end{align*}
	The integration by parts derives
	\begin{align*}
		2\int_Xe^{\chi(F)+v/T}\Re\langle\nabla^uF,\nabla^u\Delta_uF\rangle\omega_u^n
		=&-2\int_Xe^{\chi+v/T}\Big((\Delta_uF)^2+ \chi'\Delta_uF|\partial F|_u^2\Big)\omega_u^n  \\
		&-\frac{2}{T}\int_Xe^{\chi+v/T}\Delta_uF\Re\langle\nabla^u v,\nabla^u F\rangle\omega_u^n \\
		\geq&-C\int_X e^{v/T}((\tr_u\omega)^2+v\tr_u\omega)\omega_u^n
		-\frac{C}{T}\int_Xe^{v/T}\tr_u\omega\sqrt{v}|\partial v|_u\omega_u^n.
	\end{align*}
	Combining the above two inequalities yields
	\begin{align*}
		c_0\int_X e^{v/T}v^2\omega_u^n+\frac{1}{T}\int_Xe^{v/T}|\partial v|_u^2\omega_u^n
		\leq C\int_X e^{v/T}((\tr_u\omega)^2+v\tr_u\omega)\omega_u^n
		+\frac{C}{T}\int_Xe^{v/T}\tr_u\omega\sqrt{v}|\partial v|_u\omega_u^n.
	\end{align*}
	By Young's inequality and $\tr_u\omega\leq T$, we obtain
	\begin{align*}
		c_0\int_X e^{v/T}v^2\omega_u^n
		\leq CT^2\int_Xe^{v/T}\omega_u^n+CT\int_Xe^{v/T}v\,\omega_u^n.
	\end{align*}
	Using $CTv\leq\frac{c_0}{2}v^2+CT^2$, we have
	\begin{align*}
		\int_Xe^{v/T}(\frac{v}{T})^2\omega_u^n\leq C_2\int_Xe^{v/T}\omega_u^n,
	\end{align*}
	where $C_2=C(c_0,c,K,\|F\|_{L^\infty},C')>0$.
	Set $D\coloneqq\sqrt{2C_2}$. Then we have
	\begin{align*}
		\int_Xe^{v/T}\omega_u^n
		=\int_{\{v/T\leq D\}}e^{v/T}\omega_u^n+\int_{\{v/T>D\}}e^{v/T}\omega_u^n
		\leq e^D+\frac{1}{D^2}\int_Xe^{v/T}(\frac{v}{T})^2\omega_u^n 
		\leq e^D+\frac{1}{2}\int_Xe^{v/T}\omega_u^n,
	\end{align*}
	which gives that $\int_Xe^{v/T}\omega_u^n\leq 2e^D$. 
	We finish the proof by choosing $\lambda=\inf_Xe^{\chi(F)}$ and $C_\lambda=2e^D$.
\end{proof}

\begin{proof}[Proof of \textup{Proposition~\ref{prop:C2-estimate}}]
	We consider the test function $w\coloneqq e^{aF^2-bu}\tr_u\omega$.
	For simplicity, we denote $f_w\coloneqq(\int_Xw^q\omega_u^n)^{-1}w^q$. Then $\nu_{w,q}=f_w\omega_u^n$. We need to bound the entropy $\Ent_{\omega_u^n}(\nu_{w,q})$ to apply Lemma~\ref{lem:deri-Lq=ent} .
	
	Note that  $\Delta_uF^2=2F\Delta_uF+2|\partial F|_u^2$. Then there exists $C_2=C(K,\|F\|_{L^\infty})>0$ such that
	\begin{align*}
		\Delta_uF^2\geq 2|\partial F|_u^2-C_2\tr_u\omega.
	\end{align*}
	Then we have
	\begin{align*}
	   \Delta_u\log w
		=\Delta_u\log \tr_u\omega+a\Delta_uF^2-b\Delta_uu
		\geq& \Delta_u\log \tr_u\omega+2a|\partial F|_u^2-C_2a\tr_u\omega+b(\tr_u\omega-n) \\
		=&\Delta_u\log \tr_u\omega+2a|\partial F|_u^2
		+(b-C_2a)\tr_u\omega-nb.
	\end{align*}
	By Lemma~\ref{lem:integ-Chern-Lu}, we obtain
	\begin{align}
		\int_Xg\Delta_u\log w\,\omega_u^n
		\geq& (b-C_2a-K_{CL})\int_Xg\tr_u\omega\,\omega_u^n
		+(2a-\frac{1}{4})\int_Xg|\partial F|_u^2\,\omega_u^n
		-nb\int_Xg\omega_u^n \nonumber \\
		&-\left(H_u(g)\int_Xg|\partial F|_u^2\,\omega_u^n \right)^{1/2} \nonumber \\
		=&\int_Xg(\tr_u\omega+q_0|\partial F|_u^2)\,\omega_u^n
		-nb\int_Xg\omega_u^n 
		-\sqrt{H_u(g)}\left(\int_Xg|\partial F|_u^2\,\omega_u^n \right)^{1/2},
		\label{eq:Lap-ineq-integ}
	\end{align}
	where we choose $a,b>0$ such that $2a-\frac{1}{4}=q_0\coloneqq 8n$ and $b-C_2a-K_{CL}=1$.
	By setting $g=f_w$ and using $\partial\log f_w=q\partial\log w$ and integration by parts, we have
	\begin{align*}
		-\int_Xf_w\langle\partial\log f_w,\partial\log w\rangle_u\omega_u^n
		\geq \int_Xf_w(\tr_u\omega+q_0|\partial F|_u^2)\,\omega_u^n
		-nb-\sqrt{H_u(f_w)}\left(\int_Xf_w|\partial F|_u^2\,\omega_u^n \right)^{1/2}.
	\end{align*}
	By Young's inequality, we obtain
	\begin{align*}
		\frac{1}{2q}H_u(f_w)+\int_Xf_w(\tr_u\omega+(q_0-\frac{q}{2})|\partial F|_u^2)\omega_u^n\leq nb.
	\end{align*}
	For $1\leq q\leq 2q_0$, then $H_u(f_w)\leq 2nbq\leq 4nbq_0$. By Lemma~\ref{lem:ent-H_u()}, we obtain $\Ent_{\omega_u^n}(\nu_{w,q})\leq C.$
	
	For $q>2q_0$, by Lemma~\ref{lem:integrability-|par F|_u^2} and \eqref{eq:ent-ineq} with $g=\lambda T^{-1}|\partial F|_u^2$, then we have
	\begin{align*}
		\frac{\lambda}{T}\int_X |\partial F|_u^2 f_w\omega_u^n
		\leq \Ent_{\omega_u^n}(\nu_{w,q})+\log \int_Xe^{\lambda T^{-1}|\partial F|_u^2}\omega_u^n
		\leq  \Ent_{\omega_u^n}(\nu_{w,q})+C_\lambda.
	\end{align*}
	Combining with \eqref{eq:Lap-ineq-integ} yields
	\begin{align*}
		H_u(f_w)\leq 2nbq+q^2\int_Xf_w|\partial F|_u^2\omega_u^n
		\leq Bq^2T(1+\Ent_{\omega_u^n}(\nu_{w,q})),
	\end{align*}
	where $B=C(C_\lambda,\lambda,b)$.
	By Lemma~\ref{lem:ent-H_u()}, we have
	\begin{align*}
		\Ent_{\omega_u^n}(\nu_{w,q})
		\leq 2n\log(Bq^2T)+2n\log(1+\Ent_{\omega_u^n}(\nu_{w,q})).
	\end{align*}
	The elementary inequality $2n\log(1+x)\leq \frac{1}{2}x+C_n$ yields, for any $q>2q_0$, 
	\begin{align*}
		\Ent_{\omega_u^n}(\nu_{w,q})
		\leq 4n\log(Bq^2T).
	\end{align*}
	Note that $\|T\|_{L^1(\omega_u^n)}\leq C_{q_0}$ and $T\leq(1+\frac{1}{n})\|w\|_{L^\infty}$. 
	Integrating \eqref{eq:deri-Lq=ent} derives
	\begin{align*}
		\log T\leq\log\|w\|_{L^\infty}+C_n
		\leq& \int_1^{2q_0}\frac{\Ent_{\omega_u^n}(\nu_{w,q})}{q^2}\,\d q+\int_{2q_0}^\infty\frac{\Ent_{\omega_u^n}(\nu_{w,q})}{q^2}\,\d q+C_n \\
		\leq&~ C+4n\int_{2q_0}^\infty\frac{\log Bq^2}{q^2}\,\d q+\frac{2n}{q_0}\log T
		\leq C+\frac{1}{2}\log T.
	\end{align*}
	We finish the proof.
\end{proof}

\medskip

\begin{proof}[Proof of \textup{Theorem~\ref{thm:main}}]
	By Corollary~\ref{cor:C0} and Proposition~\ref{prop:C2-estimate}, we have the required $C^0$, $C^2$-estimates. Combining with Lemma~\ref{lem:integrability-|par F|_u^2}, one has $\int_Xe^{\lambda|\partial F|_\omega^2}\omega^n\leq C$ for some $\lambda>0$.
	In particular, for any $1\leq p<\infty$, we have
    $\|F\|_{W^{1,p}(X,\omega)}\leq C_p$.
    Given any $\gamma\in(0,1)$, we choose
    $p>\frac{2n}{1-\gamma}$.
	Then by Morrey's inequality, we obtain $\|F\|_{C^\gamma(X,\omega)}\leq C$ for some $C=C(\omega,p,\|F\|_{L^p},\lambda, C_\lambda)$.
	By \cite[Theorem~1.2]{WangY12}, we have $\|u\|_{C^{2,\gamma}(X,\omega)}\leq C$.
\end{proof}

\section{A fixed point proof of Theorem~\ref{thm:CC-main}}
\label{sec:A fixed point proof}
In this section, we prove the existence of cscK metric based on the estimates developed in Section~\ref{sec:C0-estimate}, \ref{sec:C2-estimate} and the Schauder fixed point argument in \cite[Section~4.2]{LiuY26}.

\bigskip

Fix $A>0$ such that $\Lambda\coloneqq \Ric(\omega)+A\omega>0$.
Fix $\gamma\in (0,1)$, we denote the Banach space
\begin{align*}
	\cB\coloneqq\left\{\phi\in C^{2,\gamma}(X):\int_X\phi\omega^n=0 \right\}, \quad
	\cB_R\coloneqq\{\phi\in\cB:\|\phi\|_\cB\leq R\},
\end{align*}
for $R>0$.

For any $\phi\in\cB$, by the Aubin--Yau theorem, Evans--Krylov and Schauder's estimates, there exists a unique solution $u_\phi\in \cH_{\omega}$ of the equation
\begin{align}
\label{eq:Aubin-Yau-equ}
	(\omega+\ddc u_\phi)^n=e^{\phi+Au_\phi}\omega^n, \quad F_\phi=\phi+Au_\phi, 
\end{align}
and for some $0<\gamma'<\gamma$,
\begin{align}
\label{eq:Aubin-Yau-estimate}
	\|u_\phi\|_{C^{4,\gamma'}(X,\omega)}
	\leq C=C(\|\phi\|_{C^{2,\gamma}(X,\omega)},\omega,A).
\end{align}
The map $\phi\mapsto u_\phi$ is continuous. Indeed, if $\phi_j\rightarrow\phi$ in $\cB$, by the uniform $C^{4,\gamma'}$-estimate, up to subsequence, $u_{\phi_j}\rightarrow u_\infty$ in $C^{4,\gamma''}$ for some $\gamma''<\gamma'$ and $u_\infty\in C^{4,\gamma''}$, which satisfying the equation \eqref{eq:Aubin-Yau-equ}. Then $u_\phi=u_\infty$ by the uniqueness.

For any $\phi\in\cB$, there exists a unique solution in $\cB$, denoted by $T(\phi)$, of the following Poisson equation
\begin{align}
\label{eq:Poisson-equ}
	\Delta_{\omega_{u_\phi}}\Big(T(\phi)\Big)
	=\tr_{\omega_{u_\phi}}\Lambda- (\bar s+nA),
\end{align}
satisfying
\begin{align}
\label{eq:Schauder-Poisson}
	\|T(\phi)\|_{C^{4,\gamma'}(X,\omega)}\leq 
	C=C(\|\phi\|_{C^{2,\gamma}(X,\omega)},A,\omega,\gamma').
\end{align}
By the uniqueness and estimates \eqref{eq:Aubin-Yau-estimate}, \eqref{eq:Schauder-Poisson}, the map $T:\cB\rightarrow\cB$ is continuous and maps bounded sets to relatively compact sets, due to the compact embedding $C^{4,\gamma'}\hookrightarrow C^{2,\gamma}$.

\medskip
 
 By a direct calculation, we have

\begin{lemma}
\label{lem:solu-equiv}
	For any $t\in[0,1]$, then $\phi=tT(\phi)$ holds iff $(u_\phi-\sup u_\phi, F_\phi)$ is a solution of the following equation
	\begin{align}
\label{eq:t-cscK-equ}
	\begin{cases}
		(\omega+\ddc u)^n=e^{F}\omega^n, \quad \sup_Xu=0, \\
		\Delta_uF=\tr_u(t\Ric(\omega)-(1-t)A\omega)-(t\bar s-(1-t)nA).
	\end{cases}
\end{align}
	Such solution is smooth.
\end{lemma}

The following entropy estimate is inspired by the arguments
of Chen--Cheng \cite[Corollary~4.16, Lemma~4.18 and the
proof of Lemma~5.1]{CC21b}.

\begin{proposition}
	\label{prop:ent-uniform-bound}
	Suppose $M$ is $G$-coercive. For all solutions of $\phi=tT(\phi)$ with $t\in[0,1)$, we have $H(u_\phi)\leq H_*$ for some constant $H_*>0$ independent of $t$.
\end{proposition}
\begin{proof}
	We denote $u=u_\phi-\sup_Xu_\phi$ the corresponding solution of \eqref{eq:t-cscK-equ}. We define the functional
	\begin{align*}
		M_t\coloneqq M+(1-t)J_\Lambda
		=tM+(1-t)(H+AJ_\omega),
	\end{align*}
	where $J_\Lambda\coloneqq E_\Lambda- (n[\Lambda][\omega]^{n-1})E$.
	By \cite[Lemma~3.5, Section~3.1.1]{BB17a}, then $u$ is the minimizer of $M_t$ over $\cH$. Then $M_t(u)\leq M_t(0)=0$.
	Since $H,J_\omega$ are nonnegative, then $M(u)\leq 0$.
	
	By coercivity of $M$, one chooses $v=\sigma\cdot u$ such that $d_1(0,v)\leq\frac{C_c}{\lambda_c}+1$. By \cite[Lemma~4.11]{CC21b}, then $M(v)=M(u)$.
	Since $M_t(u)\leq M_t(v)$, then by 
	\begin{align*}
		H(u)\leq H(u)+AJ_\omega(u)
		\leq H(v)+AJ_\omega(v)
		=M(v)+J_{\Ric(\omega)}(v)+AJ_\omega(v)
		\leq C,
	\end{align*}
	where we have used that $|J_\theta(v)|\leq C_\theta\d_1(0,v)$ and  $C=C(C_c,\lambda_c,A,\Ric(\omega))>0$.
\end{proof}

\medskip

\begin{proof}[Proof of \textup{Theorem~\ref{thm:CC-main}}]
    For $t\in[0,1)$ and $\phi=tT(\phi)$, by Proposition~\ref{prop:ent-uniform-bound}, Theorem~\ref{thm:main} and Schauder's estimate, then
    \begin{align}
    \label{eq:C2gamma-phi}
    	\|\phi\|_\cB=\left\|(F-Au)-\int_X(F-Au)\omega_u^n\right\|_{C^{2,\gamma}(X,\omega)}
    	\leq C_*=C(H_*,\gamma).
    \end{align}
    Choose $R>C_*$. We define the continuous map
    \begin{align*}
    	S(\phi)=P_R(T(\phi)), \quad 
    	P_R(v)\coloneqq \frac{Rv}{\max\{R,\|v\|_\cB\}}
    \end{align*}
    By \eqref{eq:Aubin-Yau-estimate}, \eqref{eq:Schauder-Poisson} and compactness of $T$, then $S(\cB_R)=P_R(T(\cB_R))\subseteq P_R(\bar{T(\cB_R)})$ is relative compact. 
    By Schauder's fixed point theorem, there exists a fixed point $\phi\in\cB$. If $\|T(\phi)\|_\cB>R$, then 
    \begin{align*}
    	t=\frac{R}{\|T(\phi)\|_{\cB}}\in (0,1), \quad
    	\|\phi\|_\cB=R>C_*,
    \end{align*}
    contradicting to \eqref{eq:C2gamma-phi}.
    Thus, $\|T(\phi)\|_\cB\leq R$ and $t=1$, that is, $\phi=T(\phi)$. We finish the proof.
\end{proof}


%
\renewcommand\refname{Reference}
	\bibliographystyle{alpha}
	\bibliography{Reference_cscK.bib}


\end{document}